\documentclass[11pt]{article}
\usepackage[letterpaper,margin=1in]{geometry}
\usepackage[T1]{fontenc}
\usepackage{lmodern,amsmath,amssymb,amsthm,microtype}
\usepackage{booktabs}
\usepackage{tikz}
\newif\ifprismexample
\prismexampletrue 
\usetikzlibrary{arrows.meta,calc}
\definecolor{inkblue}{RGB}{22,67,110}
\definecolor{copper}{RGB}{166,67,17}
\usepackage[colorlinks=true,linkcolor=inkblue,citecolor=inkblue,urlcolor=inkblue]{hyperref}
\hypersetup{pdftitle={The Polygonal Faces of a Convex Uniform Polytope},pdfauthor={Matthew Self}}
\newtheorem{theorem}{Theorem}
\newtheorem{lemma}[theorem]{Lemma}
\newtheorem{corollary}[theorem]{Corollary}

\DeclareMathOperator{\conv}{conv}
\newcommand{\Pg}{\{p\}}
\newcommand{\A}{A_p}
\newcommand{\inner}[2]{\langle #1,#2\rangle}
\title{The Polygonal Faces of a Convex Uniform Polytope}
\author{Matthew Self}
\date{December 31, 2026}
\begin{document}
\maketitle
\begingroup
\renewcommand{\thefootnote}{}
\begin{NoHyper}
\footnotetext{Emerald Hills, California, USA.
  Corresponding author: \texttt{matthew@mself.com}.
  ORCID 0009-0003-1103-3967.}
\end{NoHyper}
\endgroup

\begin{abstract}
We show that every polygonal face of a convex uniform polytope of
dimension $d\ge3$ is a triangle, square, pentagon, hexagon, octagon,
or decagon, unless the polytope has one of two product forms.
Any other $p$-gonal face forces a
Cartesian product $\Pg\times U$ or $\A\times U$, where $\Pg$ is a
regular $p$-gon, $\A$ is a uniform $p$-gonal antiprism, and $U$ is
a uniform polytope.
This extends the uniform case of Gr\"unbaum and Johnson's 1965
theorem to all dimensions $d\ge3$.
\end{abstract}


\section{Introduction}

In 1965 Gr\"unbaum and Johnson proved the following theorem
\cite[Theorem~2, p.~577]{GJ}.
\begin{quote}
``The only polygons that may occur as faces of a regular-faced
polyhedron, other than a prism or an antiprism, are triangles,
squares, pentagons, hexagons, octagons, and decagons.''
\end{quote}
Conway and Guy's 1965 list of convex uniform $4$-polytopes \cite{ConwayGuy},
proved complete by M\"oller in 2004~\cite{Moller}, gives the same six
polygons except for duoprisms and prisms over antiprisms.

Graham's proposed 2026 classification of convex uniform $5$-polytopes
\cite[Main Theorem]{Graham} yields the same list. Any other $p$-gonal
face forces a product of that $p$-gon with a uniform polyhedron or
of a $p$-gonal antiprism with a regular polygon.

Does Gr\"unbaum and Johnson's list suffice for every convex uniform
polytope in every dimension? We show that it does.

\begin{theorem}\label{main}
The only polygons that may occur as faces of a convex uniform
$d$-polytope $Q$, $d\ge3$, are triangles, squares, pentagons,
hexagons, octagons, and decagons, unless $Q$ has one of two product forms.

If $F$ is a $p$-gonal face of $Q$ of any other size, then $Q$ is
congruent to one of the Cartesian~products
\[
    \Pg\times U_{d-2}, \qquad \A\times U_{d-3}.
\]
Here $\Pg$ is a regular $p$-gon, $\A$ is a uniform $p$-gonal
antiprism, and $U_j$ denotes an arbitrary uniform $j$-polytope.
The decomposition can be chosen so that
the polygon factor in the first case or the antiprism bases in the
second are parallel to $F$.
\end{theorem}

Table~\ref{tab:families} shows the two product forms in low dimensions,
with $I$ denoting a unit segment.

\begin{table}[htbp]
\centering
\begin{tabular*}{.94\linewidth}{@{\extracolsep{\fill}}cccc@{}}
\toprule
Dimension & Polygon product & Antiprism product & Number of families \\
\midrule
3 & $\Pg\times I$ & $\A$ & 2 \\
4 & $\Pg\times\{q\}$ & $\A\times I$ & 2 \\
5 & $\Pg\times U_3$ & $\A\times\{q\}$ & 18 \\
6 & $\Pg\times U_4$ & $\A\times U_3$ & 81 \\
$d\ge7$ & $\Pg\times U_{d-2}$ & $\A\times U_{d-3}$ & Finite \\
\bottomrule
\end{tabular*}
\caption{Infinite families with independent integer parameters $\ge3$.
Each family is counted once, with all parameters free to vary.}
\label{tab:families}
\end{table}

In dimension five, $\Pg\times\{q\}\times I$ and $\Pg\times A_q$ each
have two parameters. The 16 one-parameter families are $\Pg\times U_3$,
where $U_3$ ranges over the five Platonic and thirteen Archimedean
solids \cite[p.~577]{GJ} other than the cube and the octahedron.

The family $\Pg\times A_q$ also appears as $\A\times\{q\}$ after
relabelling. When $p=q$, both product forms apply, depending on
whether $F$ is a copy of the polygon factor
or an antiprism base.

In dimension six we obtain $62+16+3=81$ families. Of M\"oller's 64
individual entries, the tesseract and the octahedral prism already
belong to infinite families. In general, the count follows from the
classifications in dimensions $d-2$ and $d-3$ after accounting for overlaps.
A Cartesian decomposition accounts for all polygonal faces
outside Gr\"unbaum and Johnson's list (Corollary~\ref{factorization}).
In each fixed dimension the remaining factor has only finitely many
possibilities up to similarity (Corollary~\ref{finiteness}).

\paragraph{Relation to earlier work.}
A uniform polytope is \emph{Wythoffian} if a finite reflection group acts
transitively on its vertices. For such polytopes, Gr\"unbaum and Johnson's
list has a simple explanation. Each polygonal face corresponds to two
nodes of the Coxeter--Dynkin diagram \cite[Appendix~D and Theorem~E.5]{WinterThesis}.
Unjoined nodes give a square, while nodes joined by a bond labelled $m$
give an $m$-gon or a $2m$-gon. In a connected component with at least
three nodes, the only possible bond labels are $3,4,5$, giving precisely
the six polygon sizes $3,4,5,6,8,10$. Any polygon outside the list must
therefore come from a two-node component, forcing a Cartesian polygon factor.

If all polygonal faces of $Q$ have an even number of sides, they are centrally
symmetric, so $Q$ is a zonotope and hence Wythoffian by Winter's
classification \cite[Theorem~4.11]{Winter}.

Restricting attention to \emph{simple} convex uniform $d$-polytopes, in which exactly $d$
edges meet at each vertex, Aveni \cite[Theorem~2.3(2)]{Aveni} shows that
any polygon outside the list forces a corresponding polygon factor.

Theorem~\ref{main} extends these results to all convex uniform polytopes
by allowing antiprism factors as well as polygon factors.

The author previously showed that for convex polytopes with regular
$2$-faces, a specified $p$-gon forces a Cartesian or twisted polygon
product once $p$ exceeds a dimension-dependent threshold
\cite[Theorem~C]{Self}. In each dimension finitely many such families
account for all but finitely many examples up to similarity.
For uniform polytopes the twisted product reduces to $\A\times U$
\cite[Corollary~A.3]{Self}. Theorem~\ref{main} sharpens this result
to include every $p\notin\{3,4,5,6,8,10\}$ in every dimension $d\ge3$.

As in \cite[\S7.2, Lemmas~7.1 and~7.2]{Self}, we follow parallel polygons
through supporting hyperplanes and show that distinct directions of
sufficiently large polygons are perpendicular.
Corollary~\ref{finiteness} is a special case of \cite[Corollary~C.2]{Self}.
We give independent proofs of all results here.

Our proof uses M\"oller's computer-assisted classification in dimension
four and is independent of Graham's proposed classification in dimension
five \cite{Graham}.

\paragraph{Definitions and conventions.}
All polytopes are convex. We scale uniform polytopes to unit edge length.
All products are orthogonal Cartesian products.
A polytope of dimension $d\ge3$ is \emph{uniform} if its symmetries
act transitively on its vertices and its facets are uniform.
The uniform polytopes of lower dimension are points, segments and
regular polygons.
The antiprism $\A$ is a right antiprism whose regular $p$-gonal
bases are rotated by $\pi/p$ relative to one another.

We count each polytope as a face of itself and exclude the empty face.
The \emph{direction} of a face is the linear subspace parallel to its
affine hull. Faces with the same direction are parallel.
Two planes are \emph{perpendicular} if every vector in the direction
of one is orthogonal to every vector in the direction of the other.
We take supporting hyperplanes in each polytope's affine hull.
A hyperplane is parallel to a face if its direction contains the
direction of that face. In particular, a hyperplane containing a face
is parallel to it.
A nonzero vector $n$ \emph{exposes} the face on which
$x\mapsto\inner{n}{x}$ attains its maximum. Every proper face
of a polytope can be exposed in this way.

Every face of a Cartesian product is a product of faces of its factors,
and their dimensions add.

\section{Induction}\label{sec:induction}

We prove Theorem~\ref{main} by induction on $d$. The key step is to
show that the product structure of the proper faces containing
polygons outside Gr\"unbaum and Johnson's list extends to the
whole polytope.

Let $F$ be an arbitrary $p$-gonal face of $Q$, where
$p\notin\{3,4,5,6,8,10\}$. We fix $p$ throughout the argument.
The $p$-gons of $Q$ need not all be parallel, and $p$ need not be
the only polygon size outside the list.

\paragraph{Dimension three.}
Gr\"unbaum and Johnson's theorem \cite[Theorem~2]{GJ} proves that
$Q$ is a prism or an antiprism with base $F$. Thus $Q=\Pg\times I$
or $Q=\A$.

\paragraph{Dimension four.}
The 64 individual entries in M\"oller's classification \cite{Moller}
have only the six polygon sizes in Theorem~\ref{main}, as can be seen
from the vertex neighbourhoods in \cite[pp.~92--95]{Thesis}.
The two infinite families are duoprisms $\{n\}\times\{m\}$ and
prisms over antiprisms $A_n\times I$ \cite[pp.~113--114]{Thesis}.
Here $F$ is a copy of a polygon factor or an antiprism base, giving
$Q=\Pg\times\{q\}$ or $Q=\A\times I$.

\paragraph{Inductive step.}
Suppose $d\ge5$ and assume Theorem~\ref{main} holds in dimensions
$3$ through $d-1$. Let $G$ be any proper face of $Q$ of dimension~$\ge 3$
containing a $p$-gon parallel to $F$. Since $G$ is uniform,
induction gives
$G=\Pg\times U$ or $G=\A\times U$, with the polygon factor or the
antiprism bases parallel to $F$. Both products have four geometric
properties that will allow us to recover the product structure of $Q$
from that of its proper faces.
\begin{enumerate}
\item Every supporting hyperplane of $G$ parallel to $F$ contains a
$p$-gon parallel to $F$.
\item The $p$-gons of $G$ parallel to $F$ have at most two rotational positions.
If both occur, they differ by a rotation of $\pi/p$.
\item If a $p$-gon of $G$ is not parallel to $F$, its direction is
perpendicular to that of $F$.
\item\label{prop:vertices} Every vertex of $G$ lies on a $p$-gon parallel to $F$.
\end{enumerate}
Since $F$ is arbitrary, these properties hold in every proper face of
dimension~$\ge3$ for each $p$-gon direction represented in that face.
Our goal is to extend all four properties to $Q$ itself.
Lemma~\ref{parallel} establishes the first two and Lemma~\ref{planes}
the third.

The principal difficulty is the fourth. By vertex transitivity,
it suffices to find one vertex lying on a $p$-gon in each $p$-gon direction
represented in $Q$. We establish this property and recover the
product structure of $Q$ in Sections~\ref{sec:two} and~\ref{sec:cover}.

\section{Parallel faces and perpendicular directions}\label{sec:support}

\paragraph{From proper faces to the whole polytope.}
We begin by following the $p$-gons parallel to $F$ through $Q$.
Projecting along their common direction collapses each polygon to a
point. The following lemma uses the connectivity of the edge graph
of the projection and does not require uniformity.

Write $\pi_M$ for orthogonal projection onto a subspace $M$.
The \emph{fibre} over a point consists of all points of the original
polytope projecting to it. Similarly, the \emph{lift} of a face of the
projection consists of all points of the original polytope projecting
into that face.

Since the projection of a polytope is the convex hull of its projected
vertices, every vertex of the projection is the image of a vertex of
the original polytope. The converse need not hold.

\begin{lemma}\label{parallel-faces}
Let $\mathcal F$ be a nonempty collection of parallel faces of a
$d$-polytope $P$. Write $D$ for their common direction and suppose
$\dim D\le d-2$.

Suppose that whenever a face $G$ of $P$ has a facet in $\mathcal F$,
it has a second facet in $\mathcal F$.

Then every supporting hyperplane of $P$ parallel to $D$ contains
a member of $\mathcal F$. Moreover, under orthogonal projection
onto $D^\perp$, the members of $\mathcal F$ are exactly the fibres
over the vertices of the projection.
\end{lemma}

\ifprismexample
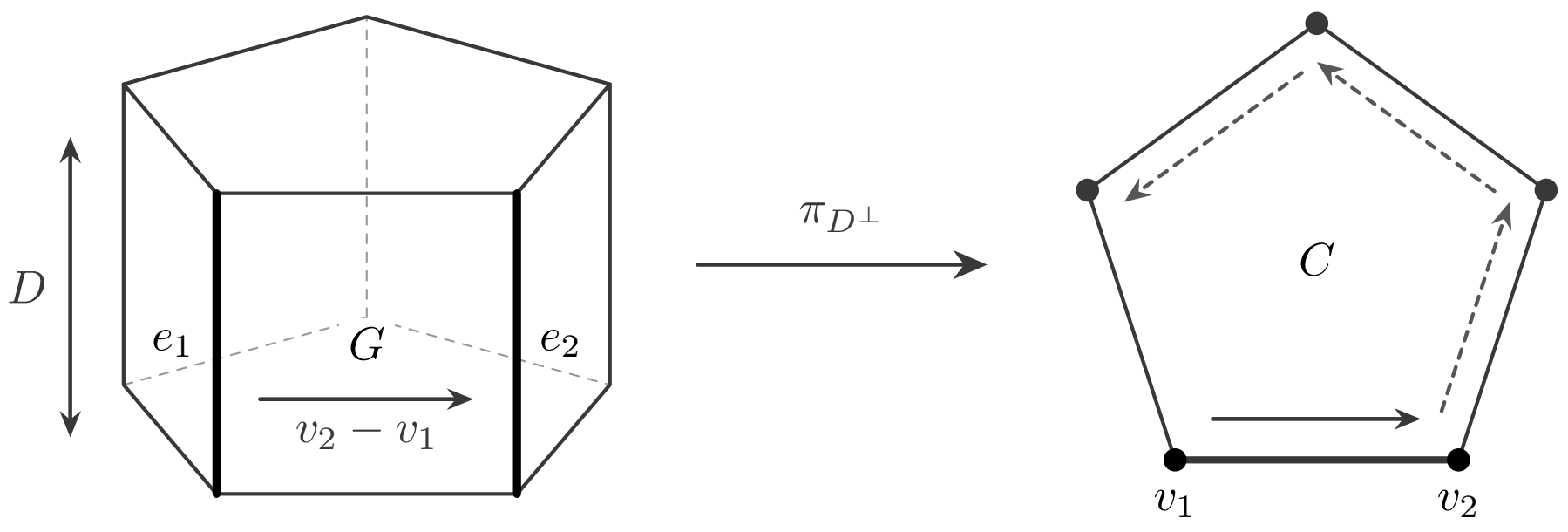
\begin{figure}[htbp]
\centering
\definecolor{slate}{gray}{0.22}
\begin{tikzpicture}[font=\small,line join=round,line cap=round,
  arr/.style={-{Stealth[length=2mm,width=1.6mm]},line width=.88pt},
  edge/.style={draw=slate,line width=.8pt},
  mark/.style={circle,inner sep=0pt,minimum size=5pt,fill=#1}]
  \begin{scope}[shift={(.29,-1.14)}]
    \foreach \i in {1,...,5}{
      \coordinate (p\i) at ({1.94*cos(162+72*\i)},{.74*sin(162+72*\i)});
      \coordinate (t\i) at ($(p\i)+(0,2.28)$);
    }
    \draw[slate!52,dash pattern=on 2pt off 2pt,thin]
      (p5)--(p4)--(p3) (p4)--(t4);
    \draw[edge] (t5)--(p5)--(p1)--(p2)--(p3)--(t3);
    \draw[edge] (t1)--(t2)--(t3)--(t4)--(t5)--cycle;
    \draw[black,line width=1.75pt] (p1)--(t1);
    \draw[black,line width=1.75pt] (p2)--(t2);
    \draw[{Stealth[length=2mm,width=1.6mm]}-{Stealth[length=2mm,width=1.6mm]},
      slate,line width=.85pt] (-2.25,-.17)--(-2.25,2.11)
      node[midway,left=1pt] {$D$};
    \node[left=1pt] at ($(p1)!.5!(t1)$) {$e_1$};
    \node[right=1pt] at ($(p2)!.5!(t2)$) {$e_2$};
    \node[fill=white,inner sep=2pt] at ($(p1)!.5!(t2)$) {$G$};
    \draw[arr,slate] (-.81,.12)--(.81,.12)
      node[midway,below=2pt,fill=white,inner sep=1pt] {$v_2-v_1$};
  \end{scope}
  \draw[slate,-{Stealth[length=2.6mm,width=2.2mm]},line width=.85pt]
    (2.80,0)--(5.00,0) node[midway,above=3pt] {$\pi_{D^\perp}$};
  \begin{scope}[shift={(7.50,0)}]
    \def\rad{1.83}
    \foreach \i in {1,...,5} \coordinate (q\i) at ({162+72*\i}:\rad);
    \draw[edge] (q1)--(q2)--(q3)--(q4)--(q5)--cycle;
    \node at (0,.04) {$C$};
    \draw[slate,line width=1.55pt] (q1)--(q2);
    \draw[arr,slate] (-.79,-1.17)--(.79,-1.17);
    \node[mark=black, label={below:$v_1$}] at (q1) {};
    \node[mark=black, label={below:$v_2$}] at (q2) {};
    \foreach \i in {3,4,5} \node[mark=slate] at (q\i) {};
    \foreach \i/\j in {2/3,3/4,4/5}{
      \draw[slate!85, line width=.83pt,shorten <=4pt,dash pattern=on 2pt off 2pt,
        -{Stealth[length=2mm,width=1.6mm]}]
        ($(q\i)!.16!(0,0)$)--($(q\j)!.16!(0,0)$);
    }
  \end{scope}
\end{tikzpicture}
\caption{The edges $e_1$ and $e_2$ project to $v_1$ and $v_2$.
The edge $v_1v_2$ lifts to the face $G$. If $e_1\in\mathcal F$,
the hypothesis on $G$ gives $e_2\in\mathcal F$.
The dashed arrows show how to reach the remaining vertices.}
\label{fig:prism}
\end{figure}
\fi

\begin{proof}
Let $C$ be the orthogonal projection of $P$ onto $D^\perp$.
Every face of $P$ with direction $D$ projects to
a vertex of $C$ and is the entire fibre over that vertex. Indeed,
choose a supporting hyperplane that meets $P$ in exactly this face.
Since it is parallel to $D$, its projection supports $C$ at a single
point, which is therefore a vertex. Every point of $P$ projecting to
this vertex lies in the original supporting hyperplane and hence in
the face.

Mark each vertex of $C$ whose fibre belongs to $\mathcal F$.
At least one vertex is marked. Let $v_1$ be marked and let $v_2$ be
any neighbour of $v_1$. Since $\dim C\ge2$, we can choose a
supporting hyperplane of $C$ meeting it in exactly the edge $v_1v_2$.
Lifting this hyperplane gives a proper face $G$ of $P$ projecting
onto that edge.
Since $G$ contains the fibre over $v_1$ with direction $D$ and
projects onto a single edge, $\dim G=\dim D+1$. Thus the fibre
over $v_1$ is a facet of $G$.

By hypothesis, $G$ has a second facet in $\mathcal F$. As we saw
above, this facet is the entire fibre over a vertex of $C$. The only
vertices of $C$ on the edge $v_1v_2$ are its endpoints, and the
first facet is already the fibre over $v_1$. The second must therefore
be the fibre over $v_2$, so $v_2$ is marked.

The edge graph of $C$ is connected, so every vertex is marked.
Now let $H$ be any supporting hyperplane of $P$ parallel to $D$.
Its projection supports $C$ and hence contains a vertex of $C$.
Thus $H$ contains the fibre over that vertex, as required.
\end{proof}

\paragraph{Parallel polygons and their phases.}
We now apply Lemma~\ref{parallel-faces} to the $p$-gons of $Q$,
considering each direction separately and keeping track of their
rotational positions.
Let $k$ be the number of distinct directions of the $p$-gons of $Q$,
and let $L_1,\ldots,L_k$ be the corresponding planes. For example,
$\Pg\times\A$ has $k=2$. One direction comes from the polygon factor
and the other from the two parallel bases of the antiprism.

By vertex transitivity, we may take
$Q$ to be inscribed in a sphere of radius $R$ centred at the origin.
Each $p$-gon is inscribed in the circle where its affine plane
intersects the circumsphere of $Q$. Its circumcentre is therefore
the orthogonal projection of the origin onto that plane.
Consequently the orthogonal projection of the polygon onto its
direction plane is centred at zero.

Choose one of the planes $L_i$ and denote it by $L$.
Let $M=L^\perp$. Write $C=\pi_M(Q)$ for the
orthogonal projection of $Q$ onto $M$.

Choose a $p$-gon parallel to $L$. Its projection onto $L$ and the polygon
obtained by rotating this image through $\pi/p$ will be called
the two possible \emph{phases}. Their vertices alternate on a regular
$2p$-gon. Only one phase need occur.

\begin{lemma}\label{parallel}
Every supporting hyperplane of $Q$ parallel to $L$ contains a
$p$-gonal face parallel to $L$.

Each such face projects to a vertex of $C$. Conversely, for each vertex
of $C$, the points of $Q$ that project to it form exactly one such face.

Each of these $p$-gons has one of the two phases.
\end{lemma}

\begin{proof}
Apply Lemma~\ref{parallel-faces} with $D=L$ and $\mathcal F$ the family
of all $p$-gons parallel to $L$ in either of the two specified phases.
By Gr\"unbaum and Johnson's theorem, every three-dimensional face
of $Q$ containing a member of $\mathcal F$ is a prism or an
antiprism with that polygon as a base. The opposite base has the
same phase in a prism and the other phase in an antiprism.
Thus both bases belong to $\mathcal F$, as required by
Lemma~\ref{parallel-faces}.

Lemma~\ref{parallel-faces} now gives the supporting hyperplane assertion
and identifies the fibres over the vertices of $C$ with the members of
$\mathcal F$. Every $p$-gon parallel to $L$ is itself such a fibre,
so no other phase occurs.
\end{proof}

We now know the fibre over each vertex of $C$. We still have to show
that these fibres contain every vertex of $Q$.

To understand how the phase can change from one polygon to the next,
we shall also need to follow entire antiprisms.

\begin{lemma}[Parallel antiprisms]\label{parallel-antiprisms}
Let $A$ be a face of $Q$ congruent to $\A$, and let $D$ be its
three-dimensional direction. Every supporting
hyperplane of $Q$ parallel to $D$ contains a face of $Q$ that is
a translate of $A$.
\end{lemma}

\begin{proof}
Apply Lemma~\ref{parallel-faces} to the translates of $A$ that are
faces of $Q$, noting that $\dim D=3\le d-2$. By M\"oller's
classification (Section~\ref{sec:induction}), every four-dimensional
face containing such a translate is either a duoprism or $\A\times I$.
Every facet of a duoprism is a prism, so only $\A\times I$ is possible.
Its two antiprism bases are translates of one another, as required.
\end{proof}

\paragraph{Perpendicular directions.}
To compare two directions by induction, we need a proper face containing
a $p$-gon in each direction. Lemma~\ref{parallel} allows us to find one.

\begin{lemma}\label{planes}
The planes $L_1,\ldots,L_k$ are pairwise perpendicular, so $2k\le d$.
If $d\ge6$ and $Q$ has a face congruent to $\A$, its axis is
perpendicular to all $k$ planes. In particular, $2k+1\le d$ in
this case.
\end{lemma}

\begin{proof}
Since $d\ge5$, any two distinct polygon planes $L_i$ and $L_j$ have
a common nonzero perpendicular normal. By Lemma~\ref{parallel}, the
proper face $G$ it exposes contains $p$-gons $F_i$ and $F_j$ parallel
to $L_i$ and $L_j$, respectively. Applying induction to $G$ with
$F_i$ as the chosen face gives $G=\Pg\times U$ or $G=\A\times U$.

Where can $F_j$ occur in this product? A polygonal face is either
the product of a polygon and a vertex or the product of two edges,
which is a square. Since $F_j$ is not a square, it must be a copy
of a polygon in one of the two factors.
In the first factor, the only $p$-gons are the polygon $\Pg$ itself
or the two parallel bases of $\A$. In either case their direction
is $L_i$. Since $L_j\ne L_i$, $F_j$ must be a copy of a $p$-gon
of $U$. The two factors are orthogonal, so $L_i\perp L_j$.

Now let $A$ be an $\A$ face with direction $D$ and bases parallel to $L_i$.
Its axis is already perpendicular to $L_i$. For $j\ne i$,
$D$ and $L_j$ together span at most five dimensions. If $d\ge6$,
a common nonzero perpendicular therefore exposes a proper face.
By Lemmas~\ref{parallel} and~\ref{parallel-antiprisms}, this face
contains both a translate of $A$ and a $p$-gon parallel to $L_j$.
Factor this face by induction using a base of the translated antiprism.
Both phases occur in direction $L_i$, forcing $\A\times Z$.
Any face containing both bases of the translated antiprism projects
onto the whole $\A$ factor. Since the antiprism itself has dimension
three, its other factor must be a vertex of $Z$.
Thus $D\perp L_j$, since $L_j$ lies in the direction of $Z$.
The $k$ planes and the antiprism axis
together account for $2k+1$ dimensions.
\end{proof}

\paragraph{Mixed edges.}
We next show that for a fixed polygon plane $L=L_i$, every change
of phase gives a translate of the same antiprism.
Again write $M=L^\perp$ and $C=\pi_M(Q)$.
By Lemma~\ref{parallel} we can label each vertex of $C$ by the phase
of its polygon fibre, $0$ or $1$. An edge joining vertices of
different phases is called \emph{mixed}. Orient each mixed edge
from phase zero to phase one.

\begin{lemma}\label{vector}
Each mixed edge of $C$ lifts to an antiprism face of $Q$ with
bases parallel to $L$. All mixed edges have the same vector.
\end{lemma}

\begin{proof}
By Lemma~\ref{parallel}, the fibres over the endpoints of each edge
of $C$ are $p$-gons. As in the proof of Lemma~\ref{parallel-faces},
the edge therefore lifts to a three-dimensional face of $Q$.
By the dimension-three case, this face is a prism or an antiprism.
For a mixed edge the bases have different
phases, so the lift is an antiprism.

The directions of any two such antiprisms share the plane $L$, so
together they span at most $3+3-2=4$ dimensions. Even when $d=5$,
a common nonzero perpendicular therefore exposes a proper face.
By Lemma~\ref{parallel-antiprisms}, this face contains a translate
of each antiprism. Both phases occur in direction $L$, so induction
gives $\A\times Z$. As in the proof of Lemma~\ref{planes}, both
translates are copies of $\A$ over vertices of $Z$. Thus the original
antiprisms are translates of one another. Their base centres lie in
$M$, so the translation preserves the phases. The oriented mixed edges
therefore have the same vector.
\end{proof}

\section{When there is a common perpendicular (\texorpdfstring{$2k<d$}{2k < d})}\label{sec:two}

We have now established the first three inductive properties for $Q$.
We say that a vertex \emph{uses} direction $i$ if it lies on a $p$-gon parallel to
$L_i$ and \emph{misses} it otherwise. Symmetries permute the planes $L_i$,
so by transitivity every vertex uses the same number of directions.
Our remaining task is to show that this number is $k$.
Since the $k$ polygon planes are pairwise perpendicular, they span
a space of dimension $2k$. We consider the cases $2k<d$ and $2k=d$
in turn.

Suppose first that $2k<d$, so we can choose a nonzero normal
perpendicular to all $k$ planes. By Lemma~\ref{parallel} the face it
exposes contains a $p$-gon in each direction. Every vertex of this face therefore uses
all $k$ directions. This is immediate if the face is a polygon and
follows from property~\ref{prop:vertices} of the inductive step otherwise.
Vertex transitivity gives the same conclusion for every vertex of $Q$.
This establishes the fourth inductive property. It remains to recover
the product structure of $Q$.

Fix the direction $L$ of the chosen face $F$, and again write
$M=L^\perp$ and $C=\pi_M(Q)$. The parallel $p$-gons over the vertices
of $C$ now account for every vertex of $Q$. If only one phase occurs,
$Q=\Pg\times C$, giving the first product in Theorem~\ref{main}.
If both phases occur, we must show that the polygons can be paired
to form parallel antiprisms.

Denote the two phases by $\Phi_0,\Phi_1\subset L$.
Let $r$ be the circumradius of a unit
$p$-gon and $\delta$ the distance between consecutive vertices of the
regular $2p$-gon formed by the two phases. A lateral edge of $\A$
has length one and projects to length $\delta<1$ in $L$, so the height
of $\A$ is $h=\sqrt{1-\delta^2}$.

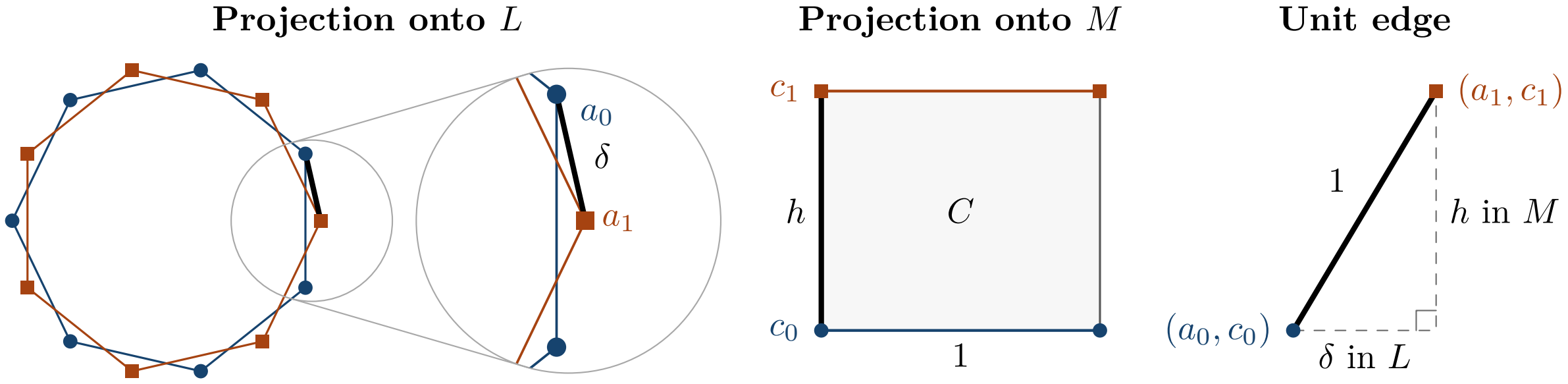
\begin{figure}[htbp]
\centering
\begin{tikzpicture}[font=\small,line cap=round,line join=round,
    phasezero/.style={circle,fill=inkblue,inner sep=0pt,minimum size=4.1pt},
    phaseone/.style={rectangle,fill=copper,inner sep=0pt,minimum size=3.8pt},
    highlighted/.style={black,line width=1.55pt}]
  \node[font=\small\bfseries] at (2.02,2.00) {Projection onto $L$};
  \node[font=\small\bfseries] at (7.98,2.00) {Projection onto $M$};
  \node[font=\small\bfseries] at (12.04,2.00) {Unit edge};
  \def\radp{1.55}
  \foreach \i in {0,...,13}
    \coordinate (a\i) at ({\i*360/14}:\radp);
  \draw[inkblue,line width=.60pt] (a1)
       \foreach \i in {3,5,...,13}{--(a\i)} -- cycle;
  \draw[copper,line width=.60pt] (a0)
       \foreach \i in {2,4,...,12}{--(a\i)} -- cycle;
  \draw[highlighted] (a1)--(a0);
  \foreach \i in {1,3,...,13} \node[phasezero] at (a\i) {};
  \foreach \i in {0,2,...,12} \node[phaseone] at (a\i) {};
  \coordinate (small) at (1.46,0);
  \coordinate (large) at (4.04,0);
  \draw[gray!68,thin] (small) circle[radius=.81];
  \foreach \a in {104,-104}
    \draw[gray!68,thin] ($(small)+(\a:.81)$)--($(large)+(\a:1.53)$);
  \begin{scope}
    \clip (large) circle[radius=1.53];
    \foreach \i in {0,1,2,3,11,12,13}
      \coordinate (b\i) at ($(large)+1.888*(a\i)-1.888*(small)$);
    \draw[inkblue,line width=.70pt] (b11)--(b13)--(b1)--(b3);
    \draw[copper,line width=.70pt] (b12)--(b0)--(b2);
    \draw[highlighted] (b1)--(b0);
    \foreach \i in {1,13} \node[phasezero,minimum size=5.5pt] at (b\i) {};
    \node[phaseone,minimum size=5.1pt] at (b0) {};
  \end{scope}
  \draw[gray!68,thin] (large) circle[radius=1.53];
  \node[anchor=west,inkblue] at ($(b1)+(.10,-.21)$) {$a_0$};
  \node[anchor=west,copper] at ($(b0)+(.03,0)$) {$a_1$};
  \node[anchor=west] at ($(b0)+(-.05,.65)$) {$\delta$};
  \pgfmathsetmacro{\offset}{1/(2*cos(180/14))}
  \pgfmathsetmacro{\heightp}{sqrt(1-\offset*\offset)}
  \def\unitlen{2.80}
  \pgfmathsetmacro{\basey}{.10-.5*\unitlen*\heightp}
  \begin{scope}[shift={({7.98-.5*\unitlen},\basey)}]
    \coordinate (c0) at (0,0);
    \coordinate (c1) at (0,{\unitlen*\heightp});
    \coordinate (d0) at (\unitlen,0);
    \coordinate (d1) at (d0|-c1);
    \fill[black!3] (c0) rectangle (d1);
    \draw[inkblue,thick] (c0)--node[below,black] {$1$} (d0);
    \draw[copper,thick] (c1)--(d1);
    \draw[black!65,line width=.60pt] (d0)--(d1);
    \draw[highlighted] (c0)--node[left] {$h$} (c1);
    \node at ($(c0)!.5!(d1)$) {$C$};
    \node[phasezero,label={[inkblue]left:$c_0$}] at (c0) {};
    \node[phaseone,label={[copper]left:$c_1$}] at (c1) {};
    \node[phasezero] at (d0) {};
    \node[phaseone] at (d1) {};
  \end{scope}
  \begin{scope}[shift={({12.04-.5*\unitlen*\offset},\basey)}]
    \coordinate (u) at (0,0);
    \coordinate (v) at ({\unitlen*\offset},{\unitlen*\heightp});
    \coordinate (w) at (v|-u);
    \draw[gray!85!black,dashed] (u)--node[below,black] {$\delta$ in $L$}
      (w)--node[right,black] {$h$ in $M$} (v);
    \draw[gray!85!black] ($(w)+(-.20,0)$) -- ++(0,.20) -- ++(.20,0);
    \draw[highlighted] (u)--node[above left=1pt] {$1$} (v);
    \node[phasezero,label={[inkblue]left:$(a_0,c_0)$}] at (u) {};
    \node[phaseone,label={[copper]right:$(a_1,c_1)$}] at (v) {};
  \end{scope}
\end{tikzpicture}
\caption{Projections of the prism $A_7\times I$ onto $L$ and $M$.
Circles and squares mark phases 0 and 1, respectively.
The bold segments show a unit edge and its two projections.}
\label{fig:phase}
\end{figure}

Since both phases occur, the connected edge graph of $C$ contains
at least one mixed edge. Lemma~\ref{vector} shows that all mixed
edges have the same vector. We must still show that every polygon
has a partner.

\begin{lemma}\label{incident}
If both phases occur, every vertex of $C$ is incident to a mixed edge.
\end{lemma}

\begin{proof}
We shall find a mixed edge at each vertex of $C$ by projecting a
suitable edge of $Q$ onto $M$. Since the projection of an edge need
not itself be an edge, we first establish a distance criterion.

Let $x,y$ be a closest pair of vertices of a polytope inscribed in
a sphere centred at the origin. Since all vertices have the same
norm, $x,y$ maximize the inner product among distinct vertices.
Thus for any third vertex $z$,
both $\inner{x}{z}$ and $\inner{y}{z}$ are at most $\inner{x}{y}$,
whereas $\inner{x}{x}>\inner{x}{y}$. Hence the functional $x+y$ is
maximized precisely at $x$ and $y$ among the vertices. The face it
exposes is therefore the segment $[x,y]$, so $x$ and $y$ are joined
by an edge.

Every vertex of $C$ has squared norm $R^2-r^2$, so $C$ is inscribed.
As in the proof of Lemma~\ref{vector}, each edge of $C$ lifts to a
prism or an antiprism. Its endpoints are the projections of the two
bases, so its length is the height of the prism or antiprism, $1$ or
$h$ respectively. Since a mixed edge exists and $h<1$, the shortest edge has
length~$h$. Thus the minimum distance between vertices is $h$, and
every pair at this distance forms an edge.

To find a mixed edge from any phase-zero vertex $c_0$ of $C$, it
therefore suffices to find a phase-one vertex $c_1$ at distance $h$.
Write points of $Q$ as $(a,b)$, with $a\in L$ and $b\in M$.
The fibre over $c_0$ is $\Phi_0\times\{c_0\}$
by Lemma~\ref{parallel}. Thus each vertex $a$ of $\Phi_0$ gives a vertex
$(a,c_0)$ of $Q$.

Choose consecutive vertices $a_0,a_1$ of the projected regular
$2p$-gon, with $a_j$ a vertex of $\Phi_j$. Only $a_1$
gives a larger value of $a\mapsto\inner{a_1}{a}$ than $a_0$ does
(Figure~\ref{fig:phase}). Since phase one occurs, some fibre
$\Phi_1\times\{b\}$ contains the vertex $(a_1,b)$ of $Q$.
The functional $(a,b)\mapsto\inner{a_1}{a}$ depends only on $a$,
so it takes a larger value at $(a_1,b)$ than at $(a_0,c_0)$.

The functional must therefore increase along some edge from $v=(a_0,c_0)$.
To see this, slice off the corner at $v$ by a hyperplane separating
$v$ from all other vertices of $Q$. This gives a cross-section of
the tangent cone at $v$. The segment from $v$ to $(a_1,b)$ meets
the section at a point where the functional has a larger value than
at $v$. By linearity, some vertex of the section also has a larger
value. This vertex lies on an edge from $v$.

Since the polygon fibres cover all vertices of $Q$, the first coordinate
of the other endpoint is a vertex of the regular $2p$-gon. Only $a_1$
increases the functional, so that endpoint is $(a_1,c_1)$ for some
phase-one vertex $c_1$ of $C$. The edge has unit length, so $|c_1-c_0|=h$.
Thus $c_0c_1$ is a mixed edge of $C$. Interchanging the phases gives
the assertion at all vertices.
\end{proof}

\begin{proof}[Completion of the proof of Theorem~\ref{main} when $2k<d$]
By Lemmas~\ref{vector} and~\ref{incident}, translation by the common
mixed edge vector $t$ takes the phase-zero vertices of $C$ onto
the phase-one vertices. We now show that $C$ is a right prism.
Let $U$ be the convex hull of the phase-zero vertices.
For every phase-zero vertex $c$, equality of $|c|$ and $|c+t|$
gives $\inner{c}{t}=-h^2/2$. Thus all phase-zero vertices lie in a
common hyperplane perpendicular to $t$, and the phase-one vertices
are their translates by $t$. Hence $C$ is a right prism over $U$
with height $h$.
Restoring the polygons at the vertices of $C$ gives
\[
 Q=\conv\bigl((\Phi_0\times U)\cup(\Phi_1\times(U+t))\bigr)
   \ \cong\ \A\times U .
\]
Indeed the direction space of $U$ is perpendicular to both $L$
and $t$, and the two polygons differ by a half-step at separation $h$.
The chosen face
$F$ is an antiprism base over a vertex of $U$. In either product
the remaining factor is uniform because it occurs as a face of $Q$.
\end{proof}

\section{When the polygon planes span the space (\texorpdfstring{$2k=d$}{2k = d})}\label{sec:cover}

When $2k=d$, the polygon planes have no common nonzero perpendicular,
but they also leave no room for the axis of an $\A$ face.

\begin{lemma}\label{coverage}
If $2k=d$, then $Q$ is the orthogonal product of $k$ regular
$p$-gons, one in each of the planes $L_1,\ldots,L_k$.
\end{lemma}

\begin{proof}
There is just one phase in each direction. We denote the phase
in direction $i$ by $\Phi_i\subset L_i$.
If two phases occurred in direction $i$, the connected edge graph
of $\pi_{L_i^\perp}(Q)$ would contain a mixed edge. By
Lemma~\ref{vector}, its lift would be an $\A$ face, which
Lemma~\ref{planes} rules out since $d=2k\ge6$.

Having ruled out $p$-gonal antiprisms, we must still show that every
vertex uses every direction. We shall first show that each vertex
can miss at most one direction, and then show that none can be missing.

Any $k-1$ of the planes still have a common perpendicular.
A nonzero normal in $L_i$ exposes a face containing $p$-gons in all
$k-1$ other directions by Lemma~\ref{parallel}. By property~\ref{prop:vertices}
of the inductive step, every vertex of that face uses those directions.
By transitivity every vertex of $Q$ therefore uses at least $k-1$
directions.

Since the $k$ mutually perpendicular polygon planes span the whole
space, we can write each vertex $v$ as a tuple of two-dimensional vectors
\[
    v=(v_1,\ldots,v_k),\qquad v_i=\pi_{L_i}(v).
\]
If $v$ uses direction $i$, it lies on a $p$-gon parallel to $L_i$.
Moving around this polygon changes only $v_i$, since $L_i$ is
perpendicular to all the other polygon planes. Thus we can replace
$v_i$ by any vertex of $\Phi_i$ without changing the other coordinates.

If every vertex uses all $k$ directions, we can vary the coordinates
successively to obtain every combination of vertices of the polygons
$\Phi_i$. Thus $Q=\prod_i\Phi_i$. The only remaining possibility is that
each vertex misses exactly one direction.

\paragraph{The missing direction.}
We rule out this possibility by showing that the missing direction
cannot change along an edge.

We now project $Q$ onto the polygon plane $L_i$ itself, rather than
onto its perpendicular complement. Let $B_i=\pi_{L_i}(Q)$ denote
the resulting polygon. Whereas $C$ has dimension $d-2$, $B_i$
has dimension two.

All the $p$-gons parallel to $L_i$ project onto the same regular
polygon $\Phi_i$. If every vertex used direction $i$, we would
therefore have $B_i=\Phi_i$. We shall show that when each vertex
misses one direction, $\Phi_i$ lies strictly inside $B_i$
(Figure~\ref{fig:missing-direction}).

Suppose a vertex $v$ of $Q$ projects to the boundary of $B_i$.
The outward normal to a supporting line there lies in $L_i$. As above,
it exposes a face of $Q$ containing $v$ whose vertices use all $k-1$
other directions.
Since each vertex misses exactly one direction, $v$ must miss $i$.

Since $B_i$ is the projection of all of $Q$, every vertex of $Q$
projects either to its boundary or to its interior. We have just seen
that vertices projecting to the boundary miss $i$. Thus every vertex
using direction $i$ projects strictly inside $B_i$.

In particular, this holds for every vertex of a $p$-gon parallel to
$L_i$. Since these vertices project to the vertices of $\Phi_i$,
convexity places the entire polygon $\Phi_i$ strictly inside $B_i$.

We now use symmetry to show that every vertex missing $i$ projects
to a vertex of $B_i$. Choose a vertex $u$ of $Q$
projecting to a vertex of $B_i$. We have just seen that $u$ misses $i$.
If $v$ is any other vertex missing $i$,
a symmetry taking $u$ to $v$ must preserve $L_i$, since it carries the
unique missing direction of $u$ to that of $v$. It therefore commutes
with projection onto $L_i$ and takes $u_i$ to $v_i$, so $v_i$ is also
a vertex of $B_i$. It follows that the symmetries preserving $L_i$
act transitively on the vertices of $B_i$.

Thus if $v$ misses direction $i$, its coordinate $v_i$ is a vertex
of the outer polygon $B_i$, and every other coordinate $v_j$ is a
vertex of the corresponding inner polygon $\Phi_j$.

\paragraph{The outer polygon.}
To compare the radii of the two polygons, we first determine the
side length of $B_i$ and then use symmetry to count its sides.
A normal exposing a side $[b,b']$ of $B_i$ exposes a face
of $Q$ whose vertices project to $b$ or $b'$. Indeed, they project
to the boundary, so they miss $i$ and hence project to vertices of
$B_i$. Both endpoints occur. Since the edge graph of this face is
connected, some edge joins the two fibres. In each other coordinate
$j$ its endpoints project to vertices of the same regular $p$-gon
$\Phi_j$ of side one. Distinct vertices of $\Phi_j$ are at least one
unit apart. Since the $i$-th coordinate already changes, no other
coordinate can change along this unit edge. Thus $|b-b'|=1$.

Let $H$ be the group induced on $L_i$ by the symmetries of $Q$
preserving $L_i$. It preserves the unique inner polygon $\Phi_i$,
so it is a subgroup of its dihedral group. Since $H$ acts transitively
on the $m$ vertices of $B_i$, the orbit--stabilizer theorem and
Lagrange's theorem show that $m$ divides $|H|$, which divides $2p$.

By transitivity, the vertices of $B_i$ lie on a circle centred at
the origin. The origin lies inside $\Phi_i$ and hence inside $B_i$.
Thus each side subtends an angle less than $\pi$ at the origin.
Equal sides therefore subtend equal angles, so $B_i$ is regular.
Its circumradius $s$ exceeds the circumradius $r$ of $\Phi_i$ by
strict containment. A unit chord therefore subtends a smaller angle
in $B_i$, so $m>p$. Hence $m=2p$. In particular, all the outer
polygons have the same circumradius $s$.

\begin{figure}[htbp]
\centering
\begin{tikzpicture}[font=\small,line join=round,line cap=round,
  uvertex/.style={circle,fill=inkblue,inner sep=0pt,minimum size=5.2pt},
  vvertex/.style={rectangle,fill=copper,inner sep=0pt,minimum size=4.7pt},
  radius/.style={line width=.8pt},point/.style={circle,inner sep=0pt,minimum size=2.6pt,fill=black}]
\pgfmathsetmacro{\outerR}{1.79}
\pgfmathsetmacro{\innerR}{\outerR/(2*cos(180/14))}
\foreach \idx/\shiftx in {i/0,j/5.02}{
  \begin{scope}[xshift=\shiftx cm]
  \node[font=\small\bfseries] at (0,2.54) {Projection onto $L_{\idx}$};
  \coordinate (O\idx) at (0,0);
  \foreach \a in {0,...,13} \coordinate (b\idx\a) at ({360*\a/14}:\outerR);
  \foreach \a in {0,...,6} \coordinate (f\idx\a) at ({90+360*\a/7}:\innerR);
  \draw[black!78,line width=.65pt] (b\idx0) \foreach \a in {1,...,13}{--(b\idx\a)}--cycle;
  \draw[black!78,fill=black!4,line width=.65pt] (f\idx0) \foreach \a in {1,...,6}{--(f\idx\a)}--cycle;
  \node at (0,-.42) {$\Phi_{\idx}$};
  \node at (0,-2.01) {$B_{\idx}$};
  \node[point] at (0,0) {};
  \end{scope}
}
\draw[radius,inkblue] (Oi)--node[pos=.69,below right,inner sep=2pt] {$s$} (bi2)
  node[uvertex]{} node[above right,inner sep=3pt] {$u_i$};
\draw[radius,copper] (Oi)--node[pos=.56,above right,inner sep=1.5pt] {$r$} (fi1)
  node[vvertex]{} node[above left,inner sep=2pt] {$v_i$};
\draw[radius,copper] (Oj)--node[pos=.69,below left,inner sep=2pt] {$s$} (bj5)
  node[vvertex]{} node[above left,inner sep=3pt] {$v_j$};
\draw[radius,inkblue] (Oj)--node[pos=.56,above left,inner sep=1.5pt] {$r$} (fj6)
  node[uvertex]{} node[above right,inner sep=2pt] {$u_j$};
\begin{scope}[shift={(10.22,0)}]
  \node[font=\small\bfseries] at (0,2.54) {Coordinate lengths};
  \coordinate (R) at (-1.29,-1.27);
  \coordinate (V) at (-1.29,1.34);
  \coordinate (U) at (1.32,-1.27);
  \draw[black!75,line width=.65pt] (V)--node[left] {$s-r$} (R)--node[below] {$s-r$} (U);
  \draw[black!70] ($(R)+(0,.17)$)--++(.17,0)--++(0,-.17);
  \draw[line width=.95pt,dash pattern=on 3pt off 2pt] (V)--node[sloped,above=2pt] {$\sqrt{2}(s-r)>1$} (U);
  \node[point] at (R) {};
  \node[below left,inner sep=2pt] at (R) {$(r,r)$};
  \node[vvertex] at (V) {};
  \node[above=2pt,copper] at (V) {$v\;\,(r,s)$};
  \node[uvertex] at (U) {};
  \node[below=2pt,inkblue] at (U) {$u\;\,(s,r)$};
\end{scope}
\end{tikzpicture}
\caption{Hypothetical configuration for $p=7$ and $m=14$.
If $u$ misses $i$ and $v$ misses $j\ne i$, their projections
exchange inner and outer positions. The last panel plots $(|x_i|,|x_j|)$ for $x=u,v$.
The dashed diagonal is a lower bound for the distance between $u$ and $v$.}
\label{fig:missing-direction}
\end{figure}
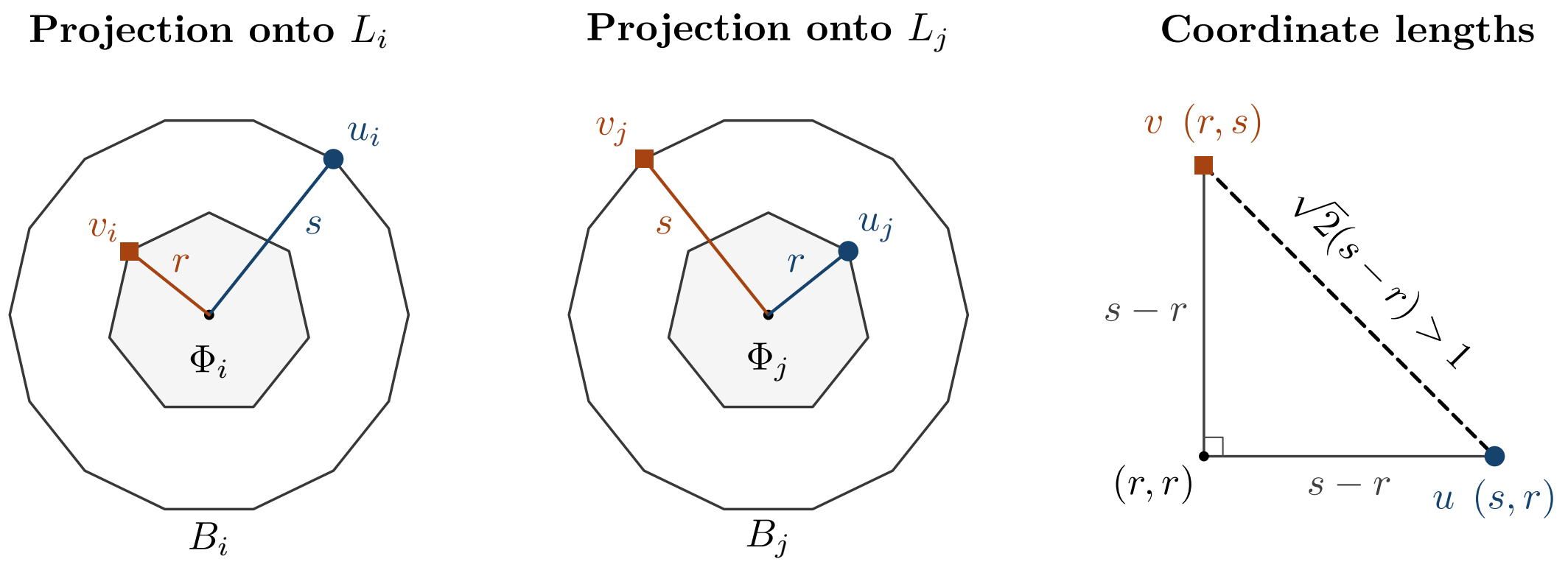

\paragraph{Changing the missing direction.}
The outer polygon has twice as many sides as the inner polygon.
The resulting difference in radii is too large for the missing
direction to change along a unit edge.
Take alternate vertices of $B_i$. They form a regular $p$-gon of
radius $s$, so its side length is $s/r$ by similarity. Each side
spans two unit edges of $B_i$ meeting at an angle greater than
$120^\circ$, so $s/r>\sqrt{3}$. Since $p\ge7$, a unit side of
$\Phi_i$ subtends less than $60^\circ$ at its centre, so $r>1$.
Consequently
\[
    s-r>\sqrt{3}-1>\frac{1}{\sqrt{2}}.
\]
If $u$ misses $i$ and $v$ misses $j\ne i$, the lengths of their
$i$-th and $j$-th coordinates change from $(s,r)$ to $(r,s)$
(Figure~\ref{fig:missing-direction}).
By orthogonality and the reverse triangle inequality,
\[
    |u-v|^2\ge (|u_i|-|v_i|)^2+(|u_j|-|v_j|)^2=2(s-r)^2>1.
\]
Thus adjacent vertices miss the same direction. Since the edge graph
of $Q$ is connected, all vertices must miss the same direction.
But every direction is used by the vertices of at least one $p$-gon,
a contradiction.
\end{proof}

Every vertex therefore uses every direction, and $Q$ is a product of
regular $p$-gons with $F$ a copy of one of the factors. Together
with the case $2k<d$ established in Section~\ref{sec:two}, this
completes the induction.

\section{Factorization and finiteness}\label{sec:conclusion}

So far we have considered one polygon size at a time. By applying
Theorem~\ref{main} repeatedly, we can account for all polygon sizes
outside Gr\"unbaum and Johnson's list at once.

\begin{corollary}[Factorization]\label{factorization}
Every convex uniform polytope $Q$ is an orthogonal Cartesian product of
a uniform polytope $U$ and zero or more factors of the form $\Pg$ or
$\A$, where $p\notin\{3,4,5,6,8,10\}$ may vary from factor to factor.
Every polygonal face of $U$ belongs to Gr\"unbaum and Johnson's list.
The factor $U$ may be a point.
\end{corollary}

\begin{proof}
If all polygonal faces of $Q$ belong to the list, take $U=Q$.
Otherwise choose a polygonal face outside the list. In dimension at
least three, Theorem~\ref{main} splits off the corresponding polygon
or antiprism factor. In dimension two, take the polygon itself as a
factor, leaving a point. Repeat on the remaining factor. Each step
reduces the dimension by at least two, so the process terminates.
Since every polygonal face of a product is a copy of a polygon in
one factor or a square, this decomposition accounts for all
polygonal faces outside the list.
\end{proof}

It remains to show that, in each fixed dimension, the factor $U$
has only finitely many possible shapes.

\begin{corollary}[Finiteness]\label{finiteness}
In each fixed dimension, only finitely many convex uniform polytopes
have all their polygonal faces in Gr\"unbaum and Johnson's list,
up to similarity.
\end{corollary}

\begin{proof}
With unit edge length it suffices to prove finiteness up to congruence.
We proceed by induction on the dimension $d$. The result is immediate
for $d\le2$ and follows for $d=3$ from the classification of convex
uniform polyhedra \cite[p.~577]{GJ}. Suppose $d\ge4$ and let $Q$ be
such a uniform $d$-polytope. Each facet of $Q$ satisfies the same
hypothesis, so by induction only finitely many facet shapes occur.

Fix a vertex $v$ of $Q$. By the closest-pair argument in the proof of
Lemma~\ref{incident}, distinct vertices of $Q$ are at least one unit
apart. Thus the open balls of radius $1/2$ about the neighbours of $v$
are disjoint and lie in the ball of radius $3/2$ about $v$. Comparing
volumes bounds the number of neighbours by $3^d$.

The neighbours lie on both the circumsphere of $Q$ and the unit sphere
about $v$, so they lie in a common hyperplane. This hyperplane cuts
each edge from $v$ at its other endpoint. Its section of the tangent
cone at $v$ is therefore the convex hull of the neighbours, a
$(d-1)$-dimensional vertex figure $V$.

Each facet of $V$ is itself the vertex figure at $v$ of a facet of $Q$.
Thus the facets of $V$ also have only finitely many possible shapes. The bound on the
number of vertices of $V$ leaves only finitely many combinatorial types,
assignments of facet shapes and identifications of their vertices.
Cauchy's rigidity theorem \cite[Theorem~27.2]{Pak} says that two
combinatorially equivalent convex polytopes of dimension at least
three are congruent if the correspondence restricts to a congruence
on each facet. Since $d-1\ge3$, each choice therefore determines
$V$ up to congruence.

The projection of $v$ onto the affine hull of $V$ is its circumcentre,
and $v$ is one unit from each vertex of $V$. Thus $V$ determines the
position of $v$ up to reflection. Together, $v$ and the vertices of $V$
determine the circumsphere of $Q$. Its radius is therefore bounded.
The same packing argument now bounds the total number of vertices of
$Q$, and a second application of Cauchy rigidity gives the result.
\end{proof}

\paragraph{Concluding remarks.}
Uniformity is essential to Theorem~\ref{main}. Without uniformity, larger
polygonal faces are possible even after excluding both Cartesian and
twisted polygon products~\cite{Self}. Their maximum size grows without
bound as the dimension increases.

Let $N_d$ denote this maximum for convex $d$-polytopes with regular
$2$-faces.
Then $N_4\ge20$ and
\[
 N_d\ge\left\lfloor\pi\sqrt{2(d-2)}\right\rfloor
 \qquad(d\ge4)
\]
\cite[\S5.3]{Self}. The exact value of $N_d$ remains unknown for $d\ge5$.

Winter \cite[Observation~E.10]{WinterThesis} asks whether non-prismatic
non-Wythoffian uniform polytopes exist in dimension five or higher.
Here \emph{non-prismatic} means that the polytope admits no nontrivial
Cartesian decomposition. Theorem~\ref{main} implies that any such polytope
can have only triangles, squares, pentagons, hexagons, octagons and
decagons as polygonal faces.

For convex uniform polytopes, Graham \cite{Graham} has proposed an
enumeration in dimension five.
It remains to enumerate the polytopes of Corollary~\ref{finiteness}
in higher dimensions.

\section*{Research process and use of AI}
This investigation grew out of my earlier work on convex polytopes
with regular $2$-faces \cite{Self}. OpenAI Codex (GPT-6) conjectured
that the cutoff of ten would hold in every dimension for convex uniform
polytopes. Codex developed an initial proof and identified the
extension to heptagons and nonagons. It also supplied the proof of
Corollary~\ref{finiteness}.

I worked with Codex to simplify the proof and improve its exposition
through successive revisions. Among other contributions, I proposed
treating separately the case in which the polygon planes span the
space and suggested following parallel antiprisms as well as
parallel $p$-gons. Codex explored alternative proofs, reviewed the literature,
drafted the manuscript, wrote the TikZ code for the figures and conducted
preliminary reviews of the mathematical arguments.
An additional pre-submission review was obtained from Anthropic's
Claude Fable 5.2.

I have verified the mathematical arguments in this paper and take
responsibility for the claims, references, figures and final text.


\begin{thebibliography}{99}

\bibitem{GJ}
B. Gr\"unbaum and N. W. Johnson,
\href{https://doi.org/10.1112/jlms/s1-40.1.577}{The faces of a regular-faced polyhedron},
J. London Math. Soc. \textbf{40} (1965), 577--586.

\bibitem{ConwayGuy}
J.~H. Conway and M.~J.~T. Guy, \emph{Four-dimensional Archimedean polytopes},
in \emph{Proceedings of the Colloquium on Convexity} (Copenhagen, 1965),
K{\o}benhavns Universitets Matematiske Institut, 1967, 38--39.

\bibitem{Moller}
M. M\"oller, \href{https://doi.org/10.1007/BF03322887}{4-dimensionale Archimedische Polytope},
Results Math. \textbf{46} (2004), 271--360.

\bibitem{Graham}
P. Graham, \emph{The convex uniform 5-polytopes: a computer-assisted
classification}, preprint (2026), \href{https://hexagonmath.org/2611.00845v1}{Hexagon 2611.00845v1}.

\bibitem{WinterThesis}
M. Winter, \href{https://martinwintermath.github.io/pdf/phd/thesis.pdf}{\emph{Spectral Realizations of Symmetric Graphs, Spectral
Polytopes and Edge-Transitivity}}, dissertation, Technische Universit\"at
Chemnitz, 2021.

\bibitem{Winter}
M. Winter, \href{https://doi.org/10.1007/s00454-021-00303-6}{Classification of vertex-transitive zonotopes},
Discrete Comput. Geom. \textbf{66} (2021), 1446--1462.

\bibitem{Aveni}
A. Aveni, \emph{Simple uniform polytopes in every dimension},
preprint (2026), \href{https://arxiv.org/abs/2612.21008v1}{arXiv:2612.21008v1}.

\bibitem{Self}
M. Self, \emph{Convex polytopes with regular $2$-faces: infinite families
and finitely many exceptions}, preprint (2026),
\href{https://arxiv.org/abs/2612.03237}{arXiv:2612.03237}.

\bibitem{Thesis}
M. M\"oller, \href{https://ediss.sub.uni-hamburg.de/handle/ediss/689}{\emph{Vierdimensionale Archimedische Polytope}},
Dissertation, Universit\"at Hamburg, 2004.

\bibitem{Pak}
I. Pak, \href{https://www.math.ucla.edu/~pak/geompol8.pdf}{\emph{Lectures on Discrete and Polyhedral Geometry}},
lecture notes, 20 April 2010.

\end{thebibliography}
\end{document}